\documentclass[11pt]{article}
\usepackage[margin=1in]{geometry}
\usepackage{amsmath,amssymb,amsthm}
\usepackage[authoryear,round]{natbib}
\usepackage[hidelinks]{hyperref}
\newtheorem{theorem}{Theorem}[section]
\newtheorem{lemma}[theorem]{Lemma}
\newtheorem{proposition}[theorem]{Proposition}
\newtheorem{corollary}[theorem]{Corollary}
\theoremstyle{definition}

\theoremstyle{remark}
\newtheorem{remark}[theorem]{Remark}
\title{Certified Reconstruction of Reduced Plane Graphs\\
from Sampled Noisy Concise Euler Characteristic Curves}
\author{Faton M. Berisha\thanks{Department of Mathematics, Faculty of Mathematics and Natural Sciences, University of Prishtina, Prishtina, Kosovo. Email: \texttt{faton.berisha@uni-pr.edu}. ORCID: \url{https://orcid.org/0000-0001-8730-2375}.}
\and Nimete Sh. Berisha\thanks{Corresponding author. Faculty of Economics, University of Prishtina, Prishtina, Kosovo. Email: \texttt{nimete.berisha@uni-pr.edu}. ORCID: \url{https://orcid.org/0000-0002-8810-6306}.}}
\date{}
\begin{document}
\maketitle
\begin{abstract}
We establish certified reconstruction of reduced straight-line plane graphs
from finitely sampled noisy concise Euler characteristic curves under explicit
sampling and geometric separation hypotheses. A one-nonzero-event-per-cell
observation condition permits exact integer jump recovery despite bounded
horizontal deformation and additive ordinate noise. Antipodal cardinal
measurements and a certified pairing direction recover the vertices with
Euclidean error at most $\sqrt2\eta$, where $\eta=\omega+\Delta/2$.
For adjacency reconstruction we introduce collective identifiability: the
jump equations from a finite set of admissible directions form a full-column-rank
linear system. This condition is strictly weaker than the pair-isolation
criterion, which remains a sufficient special case. The collective procedure
requires at most $6+\binom n2$ successful directional observations, compared
with $6+n(n-1)$ for pair isolation. For rational reconstructed coordinates,
we give polynomial-bit selection of collectively identifying directions.
A separate promised-observation algorithm has polynomial bit complexity,
but neither result certifies arbitrary noisy sample acquisition or failure
of the underlying observation promises. A quantitative clearance condition
ensures that the recovered straight-line realization is plane. We also
exhibit visibility, sampling, pairing, and direction-selection obstructions.
\end{abstract}
\medskip
\noindent\textbf{Keywords.} Euler characteristic curve; inverse reconstruction; plane graph; noisy sampled data; certified algorithm; topological data analysis
\par\medskip
\noindent\textbf{2020 Mathematics Subject Classification.} Primary 55N31, 68U05; Secondary 52C45, 65D18.

\section{Introduction}
\label{sec:introduction}

Directional topological transforms summarize an embedded shape by scanning it
with height functions and recording topological information in each direction.
This viewpoint belongs to the broader framework of Euler calculus and Euler
integral geometry, in which Euler characteristic serves as a finitely additive
measure and supports integral transforms, inversion formulae, and applications
to tomography, sensing, and data analysis
\cite{schapira:tomography-constructible:1995,curry-g-r:euler-calculus:2012}.
For the Euler characteristic transform (ECT), the directional summary is an
integer-valued Euler characteristic curve. The parallel persistent homology
transform records persistence diagrams of the same height filtrations and was
introduced as an injective shape descriptor for planar shapes and surfaces
\cite{turner-m-b:persistent-homology-transform:2014}. The ECT likewise admits inversion through Euler
integral transforms, and finite-direction sufficiency is available on
geometrically controlled classes
\cite{ghrist-l-m:homology-ect:2018,curry-m-t:directions-topological-transforms:2022}.
These results establish that directional topological data can determine a
shape, but their finite-direction sufficiency statements do not themselves
provide the sampled-noisy vertex-localization and exact-adjacency certificate
proved below. In particular, our bound counts directions on a successful
instance satisfying explicit separation conditions, rather than asserting a
uniform reconstruction guarantee for arbitrary sampled curves.

\subsection*{Scope of the contribution}
Our claim is a conditional, quantitative inverse guarantee for sampled concise
Euler curves: the recovered vertices are localized with an explicit error
bound, while the abstract adjacency is recovered exactly on instances meeting
observable separation and isolating-direction certificates. This differs in
its observation model and error accounting from the exact finite-curve
reconstruction of Fasy et al.; it does not claim a new general injectivity
theorem, a better asymptotic directional-query order, or an unconditional
polynomial-time algorithm. In particular, exact reconstruction from rich
persistence data and forward ECT stability address distinct information and
stability questions. The strict success conditions are substantive
restrictions, not consequences of reducedness alone.

The inverse problem is especially delicate for \emph{concise} Euler curves.
At a vertex of a filtered graph, a new vertex and several incident edges may
enter at the same height, so their Euler contributions can cancel. A vertex
can therefore be absent from an individual curve even when its height is a
geometric critical value. Fasy, Micka, Millman, Schenfisch, and Williams
identified this visibility difficulty and proved that plane graphs without
degree-two vertices can nevertheless be reconstructed from finitely many exact
Euler characteristic curves
\cite{fasy-m-m-s-w:reconstruction-ecc:2018}. That exact reconstruction result
is the closest predecessor of the present work.

Two neighboring lines of research clarify the boundary of our problem. First,
forward stability asks how perturbing a shape changes its transform. Marsh
and Beers prove ECT stability for compact one-dimensional shapes under a
geometry-sensitive metric and construct a consistent statistical estimator
under independent ambient noise
\cite{marsh-b:stability-ect:2026}. George, Osborn, Munch, Ridgley, and Wang
bound a distance between ECTs of two embeddings of the same abstract
simplicial complex
\cite{george-o-m-r-w:stability-ect-perturbed-embedding:2025}. Our problem has
the opposite direction: the abstract adjacency is unknown and must be
recovered from noisy directional observations. Second, verbose directional
transforms retain separate simplex-level information that concise Euler curves
may cancel. Explicit finite faithful discretizations are known for verbose
variants
\cite{fasy-m-m-s-w:faithful-verbose:2026}; those results concern a richer
datum and do not resolve the concise inverse problem treated here.

\subsection*{Position relative to finite-direction reconstruction}
The finite-direction recovery of reduced plane graphs from exact concise
Euler characteristic curves in
\cite{fasy-m-m-s-w:reconstruction-ecc:2018} is an essential predecessor,
not a claim of novelty here. Our additional observation model uses noisy
finite samples with an explicit event-isolation promise; the certificates
therefore apply only when that promise and the stated geometric margins
hold. The collective rank criterion uses several jump equations together,
whereas pair isolation asks for an individual order reversal for every
potential edge. This distinction both enlarges the certified geometric
class and improves the conditional successful-direction count. Neither
conclusion concerns unconditional event discovery from arbitrary grids.

\subsection{Contributions}
The pair-isolation method below is complemented by a conditional
collective-identifiability theorem.  Both rely on the stated complete
event-extraction promises; the collective query bound counts successful
directional observations rather than sampling or acquisition attempts.

We establish an end-to-end deterministic reconstruction theorem for reduced
straight-line plane graphs from finitely sampled noisy concise Euler
characteristic curves. The observation model allows a bounded horizontal
deformation of each curve, a uniform sampling grid of mesh $\Delta$, and
additive sample-value error strictly below $1/2$. Under a one-event-per-cell
resolution hypothesis, rounding and change-point detection recover every
nonzero Euler event with its exact integer jump and with location error
\[
  \eta=\omega+\frac{\Delta}{2},
\]
where $\omega$ bounds the horizontal deformation.

The reconstruction then proceeds in three certified stages.
\begin{enumerate}
  \item Antipodal cardinal queries recover the two coordinate sets. The
        identity
        \[
          J_s(p)+J_{-s}(p)=2-\deg(p)
        \]
        guarantees that every vertex of a reduced graph is visible in at
        least one member of each antipodal pair. Under
        $4\eta<\gamma_{\rm card}(G)$, threshold clustering gives coordinatewise
        error at most $\eta$.
  \item A further certified antipodal direction resolves the unlabeled
        coordinate pairing. If its noisy Cartesian candidate-grid gap
        satisfies
        \[
          \widehat\delta>(4+2\sqrt2)\eta,
        \]
        the reconstructed vertex set is unique within the candidate grid and
        has Euclidean error at most $\sqrt2\eta$.
  \item For each reconstructed vertex pair, two directions that isolate its
        order reversal recover adjacency exactly. The criterion is
        orientation invariant, and the sufficient observable margin is
        \[
          M_{pq}>2(1+\sqrt2)\eta.
        \]
\end{enumerate}
Combining the stages yields exact combinatorial recovery and controlled
geometric reconstruction from at most
\[
  n(n-1)+6
\]
directional curves on a successful run. If the vertex error is smaller than
half the disjoint-simplex clearance, the returned straight-line realization
is plane.

\subsection{Scope and certification}
The conditioning hypotheses are part of the theorem rather than hidden
regularity assumptions. They cover cardinal separation, sampling resolution,
a separating pairing direction, and pairwise isolating edge directions. We
also record the corresponding obstructions: degree-two antipodal
invisibility, unresolved cancellation within a sampling cell, candidate-grid
collision, parallel critical directions, and loss of planarity clearance.
When a sufficient certificate is unavailable, the procedure does not infer a
negative graph-theoretic conclusion.

The direction searches used here enumerate a dense rational family. They
terminate under the strict success hypotheses because the successful sets are
open. For arbitrary real-valued input, this dense search does not certify
failure in finite time. Under the separate rational finite-bit and
promised-observation contract of Theorem~\ref{thm:promised-polynomial},
exact critical-angle optimization instead yields a terminating geometric
YES/NO search and an explicit algorithmic FAIL outcome. Neither outcome
verifies the hidden observation promises.

\subsection{Organization}
Section~\ref{sec:setting} introduces reduced plane graphs, concise jumps, and
the sampled observation model, and proves event extraction. Section
\ref{sec:vertices} develops antipodal observability, cardinal recovery, and
adaptive coordinate pairing. Section~\ref{sec:edges} proves the
orientation-invariant adjacency theorem. Section~\ref{sec:main-theorem}
assembles the global reconstruction result, query bound, and planarity
corollary. Section~\ref{sec:obstructions} records the sharp boundaries and
failure modes of the certificates.

The collective measurement formulation in Section~\ref{subsec:collective} strengthens the edge-reconstruction guarantee: full-rank jump equations replace individual pair isolation, while the original isolation criterion remains a sufficient special case.

\section{Plane graphs, concise Euler curves, and sampled observations}
\label{sec:setting}

\subsection{Reduced straight-line plane graphs}
Let $G=(V,E)$ be a finite simple graph with a straight-line plane embedding
$V\subset\mathbb R^2$.  We call $G$ \emph{reduced} if
\[
  \deg(p)\neq 2
  \qquad (p\in V).
\]
For $s\in S^1$, define the height
\[
  h_s(p)=\langle p,s\rangle.
\]
The direction $s$ is \emph{generic for $V$} when $h_s$ is injective on $V$.
For generic $s$, the lower degree of $p$ is
\[
  d_s^-(p)=
  \#\{q\in V:\{p,q\}\in E,
                  \ h_s(q)<h_s(p)\}.
\]

Let $G_{s,t}$ be the lower-star subcomplex consisting of all simplices whose
vertices have height at most $t$.  Its concise Euler characteristic curve is
\[
  \chi_s(t)=\chi(G_{s,t}).
\]
When the filtration crosses $h_s(p)$, one vertex and exactly $d_s^-(p)$
incident edges enter.  Hence the jump at $p$ is
\begin{equation}
  J_s(p)=1-d_s^-(p).
  \label{eq:concise-jump}
\end{equation}
Only nonzero jumps are visible in the concise curve.  Equivalently, its signed
jump measure is
\[
  \mu_{G,s}
  =\sum_{p\in V:\,J_s(p)\neq0}
      J_s(p)\,\delta_{h_s(p)}.
\]
The exact curve and this signed measure determine one another because
$\chi_s$ has zero baseline and is recovered by cumulative summation.

\subsection{Sampled noisy observations}
Fix a compact observation interval $[A,B]$ and a uniform grid
\[
  A=t_0<t_1<\cdots<t_N=B,
  \qquad t_i-t_{i-1}=\Delta.
\]
For each queried direction $s$, let
$\lambda_s:[A,B]\to[A,B]$ be an increasing homeomorphism satisfying
\[
  \|\lambda_s-\operatorname{id}\|_\infty\leq\omega.
\]
The horizontally deformed curve is
\[
  \chi_s^{\lambda_s}(t)=\chi_s(\lambda_s^{-1}(t)).
\]
We observe
\begin{equation}
  Y_{s,i}=\chi_s^{\lambda_s}(t_i)+\xi_{s,i},
  \qquad
  |\xi_{s,i}|\leq\varepsilon<\frac12.
  \label{eq:sampled-observation}
\end{equation}
In every queried direction $s$, each deformed nonzero event location
$\lambda_s(h_s(p))$ lies strictly inside the observation interval $(A,B)$.
In particular, no nonzero event occurs at the initial sample $t_0=A$,
where the extraction rule has no preceding sample. We also assume that
each grid cell $(t_{i-1},t_i]$ contains at most one such event in every
direction queried by the reconstruction procedure.

Define
\[
  Z_{s,i}=\operatorname{round}(Y_{s,i}).
\]
Whenever $Z_{s,i}\neq Z_{s,i-1}$, the extraction rule returns an event at
\[
  \widehat\tau_{s,i}=\frac{t_{i-1}+t_i}{2}
\]
with jump
\[
  \widehat J_{s,i}=Z_{s,i}-Z_{s,i-1}.
\]

\begin{theorem}[Sampled event extraction]
\label{thm:event-extraction}
Under the preceding observation hypotheses, the extracted events are in
bijection with the nonzero events of the exact concise Euler curve.  Their
jump values are exact, and corresponding locations satisfy
\[
  |\widehat\tau-	au|
  \leq
  \eta,
  \qquad
  \eta:=\omega+\frac{\Delta}{2}.
\]
\end{theorem}

\begin{proof}
Since the exact curve is integer-valued and the sample error is strictly less
than $1/2$, nearest-integer rounding gives
$Z_{s,i}=\chi_s^{\lambda_s}(t_i)$.  A grid cell with no event has equal endpoint
values.  A cell containing exactly one event has endpoint difference equal to
that event's nonzero integer jump.  Thus detected cells and deformed nonzero
events correspond bijectively and jump values are exact.  The midpoint of a
cell is within $\Delta/2$ of its event, while horizontal deformation moves the
exact event by at most $\omega$.  The stated bound follows.
\end{proof}

\begin{remark}[A sufficient resolution condition]
If consecutive exact nonzero event locations satisfy
\[
  \operatorname{sep}(\chi_s)>\Delta+2\omega
\]
and the first and last exact events have distance greater than $\omega$ from
the endpoints of the observation interval, then the hypotheses of
Theorem~\ref{thm:event-extraction} hold in direction $s$.
\end{remark}

\begin{remark}[Scope]
The extraction theorem is deterministic.  It does not treat stochastic noise
or unresolved multiple events in one grid cell.  Those cases require a
different change-point model or adaptive refinement theory.
\end{remark}

\section{Antipodal observability and vertex reconstruction}
\label{sec:vertices}

Throughout this section, the sampled observation hypotheses of
Section~\ref{sec:setting} are assumed in every queried direction.  Thus the
extracted nonzero events have exact integer jump values and location error at
most
\[
  \eta=\omega+\frac{\Delta}{2}.
\]

\subsection{Antipodal observability}
For a generic direction $s$, reversing the direction exchanges the lower and
upper neighbors of each vertex.  Consequently,
\[
  d_{-s}^-(p)=\deg(p)-d_s^-(p).
\]
Combining this identity with~\eqref{eq:concise-jump} gives the basic
antipodal relation.

\begin{lemma}[Antipodal jump identity]
\label{lem:antipodal-jump}
For every vertex $p$ and every direction $s$ for which both $s$ and $-s$ are
generic,
\[
  J_s(p)+J_{-s}(p)=2-\deg(p).
\]
In particular, if $G$ is reduced, then every vertex has a nonzero jump in at
least one of the directions $s$ and $-s$.
\end{lemma}

\begin{proof}
The first identity follows from
\[
  J_s(p)+J_{-s}(p)
  =2-d_s^-(p)-d_{-s}^-(p)
  =2-\deg(p).
\]
If both jumps vanished, then the identity would force $\deg(p)=2$, contrary
to reducedness.
\end{proof}

Given observations in $s$ and $-s$, we express both event sets in the common
$s$-coordinate by changing the sign of the locations extracted from $-s$.
The resulting pooled set contains at least one observation for every reduced
vertex and at most two observations for any one vertex.

\subsection{Recovery of the cardinal coordinate sets}
Let $e_1=(1,0)$ and $e_2=(0,1)$.  Assume that both cardinal directions are
generic, so the exact $x$- and $y$-coordinates are pairwise distinct.  Define
\[
  \gamma_{\rm card}(G)
  =\min_{p\neq q}
    \min\{|\langle p-q,e_1\rangle|,
           |\langle p-q,e_2\rangle|\}.
\]
For $s\in\{e_1,e_2\}$, join two pooled observed locations whenever their
distance is at most $2\eta$, and take the connected components of this
threshold graph as clusters.  Select one representative from each cluster,
for example its arithmetic mean.

\begin{theorem}[Robust cardinal coordinate recovery]
\label{thm:cardinal-recovery}
Let $G$ be reduced with $n=|V|\geq2$, and suppose the cardinal directions are generic.  If
\[
  4\eta<\gamma_{\rm card}(G),
\]
then the four queried directions $\pm e_1,\pm e_2$ recover exactly $n$
clusters in each coordinate.  The resulting coordinate sets
\[
  \widehat X=\{\widehat x_1,\ldots,\widehat x_n\},
  \qquad
  \widehat Y=\{\widehat y_1,\ldots,\widehat y_n\}
\]
admit unique order-preserving matchings to the exact coordinate sets
$X=\{x_1,\ldots,x_n\}$ and $Y=\{y_1,\ldots,y_n\}$ satisfying
\[
  |\widehat x_i-x_i|\leq\eta,
  \qquad
  |\widehat y_i-y_i|\leq\eta.
\]
\end{theorem}

\begin{proof}
By Lemma~\ref{lem:antipodal-jump}, every vertex contributes at least one
pooled location.  Two observations generated by the same vertex are at most
$2\eta$ apart.  Observations generated by distinct vertices are at least
\[
  \gamma_{\rm card}(G)-2\eta>2\eta
\]
apart.  Hence the threshold components coincide exactly with the vertex
classes.

Every representative lies within $\eta$ of its true coordinate.  Since the
exact coordinates are separated by more than $4\eta$, their order is
preserved, and sorting gives the unique order-preserving matching.
\end{proof}

The theorem recovers the two coordinate sets but not yet the pairing between
an $x$-coordinate and a $y$-coordinate.

\subsection{The noisy Cartesian candidate grid}
Form
\[
  \widehat C=\widehat X\times\widehat Y.
\]
If $p=(x_i,y_j)$ is a true vertex, define its associated candidate by
\[
  \widehat p=(\widehat x_i,\widehat y_j).
\]
Then
\begin{equation}
  \|\widehat p-p\|_2\leq\sqrt2\,\eta.
  \label{eq:candidate-error}
\end{equation}
The unknown set of the $n$ associated candidates is denoted by
$\widehat V_\star\subset\widehat C$.

For $u\in S^1$, define the observable candidate-grid gap
\[
  \widehat\Delta(u)
  =\min_{c\neq c'\in\widehat C}
     |\langle c-c',u\rangle|.
\]
Since $\widehat C$ is finite and has distinct points, generic directions for
$\widehat C$ exist and
\[
  \max_{u\in S^1}\widehat\Delta(u)>0.
\]

\begin{lemma}[Projection transfer]
\label{lem:projection-transfer}
For distinct true vertices $p,q$ and their associated candidates
$\widehat p,\widehat q$,
\[
  |\langle p-q,u\rangle|
  \geq
  |\langle\widehat p-\widehat q,u\rangle|
  -2\sqrt2\,\eta.
\]
Consequently,
\[
  \gamma_u(V):=
  \min_{p\neq q}|\langle p-q,u\rangle|
  \geq\widehat\Delta(u)-2\sqrt2\,\eta.
\]
\end{lemma}

\begin{proof}
By~\eqref{eq:candidate-error}, each projected vertex error is at most
$\sqrt2\eta$.  The reverse triangle inequality gives the first assertion,
and minimization gives the second.
\end{proof}

\subsection{Adaptive recovery of the coordinate pairing}
Choose a direction $u$ from the reconstructed candidate grid together with a
certified lower bound
\[
  \widehat\delta\leq\widehat\Delta(u).
\]
Query the event extractor in $u$ and $-u$, express both sets in the common
$u$-coordinate, and cluster the pooled locations at threshold $2\eta$.  Let
$\widehat H_u$ contain one representative per cluster and put
\[
  r_h=(1+\sqrt2)\eta.
\]

\begin{theorem}[Certified adaptive coordinate pairing]
\label{thm:coordinate-pairing}
Assume the hypotheses of Theorem~\ref{thm:cardinal-recovery}.  Suppose the
selected direction satisfies
\[
  \widehat\delta>(4+2\sqrt2)\eta.
\]
Then the antipodal observations in $u$ and $-u$ recover exactly one event
cluster per true vertex.  Moreover, every representative
$\widehat t\in\widehat H_u$ has exactly one candidate $c\in\widehat C$ such
that
\[
  |\langle c,u\rangle-\widehat t|
  \leq r_h.
\]
The selected candidates are precisely $\widehat V_\star$.  Hence the
reconstructed vertex set $\widehat V$ admits the unique correspondence
induced by the sorted coordinate matchings and satisfies
\[
  \max_{p\in V}\|\widehat p-p\|_2
  \leq\sqrt2\eta.
\]
\end{theorem}

\begin{proof}
Lemma~\ref{lem:projection-transfer} gives
\[
  \gamma_u(V)
  \geq\widehat\delta-2\sqrt2\eta
  >4\eta.
\]
Thus the same clustering argument used in
Theorem~\ref{thm:cardinal-recovery} yields exactly one event cluster per
vertex.

Let $\widehat t(p)$ be the representative belonging to $p$.  Its associated
candidate satisfies
\[
\begin{aligned}
  |\langle\widehat p,u\rangle-\widehat t(p)|
  &\leq
  |\langle\widehat p-p,u\rangle|
  +|\langle p,u\rangle-\widehat t(p)| \\
  &\leq(1+\sqrt2)\eta=r_h.
\end{aligned}
\]
If a second candidate $c\neq\widehat p$ passed the same test, then
\[
  |\langle c-\widehat p,u\rangle|
  \leq2r_h.
\]
This contradicts
\[
  |\langle c-\widehat p,u\rangle|
  \geq\widehat\Delta(u)
  \geq\widehat\delta
  >(4+2\sqrt2)\eta
  >2(1+\sqrt2)\eta.
\]
Thus every event selects its unique associated candidate.  The final error
bound follows from~\eqref{eq:candidate-error}.
\end{proof}

\begin{remark}[Direction search]
As an alternative existence argument for real-valued input, a dense rational parametrization of $S^1$ gives
a search that terminates
whenever a direction satisfying the strict pairing inequality exists.  The
successful set is open by continuity of $\widehat\Delta$.  This observation
supports the successful-run theorem but does not by itself provide a finite
certificate when no qualifying direction exists.
\end{remark}

\begin{remark}[Finite-bit selection]
Under the rational candidate and observation contract of
Theorem~\ref{thm:promised-polynomial}, the successful pairing direction
can instead be selected by an exact finite critical-angle search.
\end{remark}

\section{Certified adjacency recovery}
\label{sec:edges}

Assume that Section~\ref{sec:vertices} has produced a reconstructed vertex
set $\widehat V$ and a correspondence $p\mapsto\widehat p$ satisfying
\begin{equation}
  \|\widehat p-p\|_2\leq\sqrt2\eta
  \qquad (p\in V).
  \label{eq:vertex-error-edge-section}
\end{equation}
We give two certified routes to adjacency recovery: collective linear
identifiability from complete directional jump vectors, and the
pair-isolation criterion as a concrete sufficient condition.

\subsection{Complete jump-vector assignment}
For a direction $s$, define the reconstructed projection gap
\[
  \Delta_s(\widehat V)
  =\min_{\widehat a\neq\widehat b}
    |\langle\widehat a-\widehat b,s\rangle|.
\]
An extracted nonzero event generated by $p$ has location $\widehat t$
satisfying
\[
\begin{aligned}
  |\widehat t-\langle\widehat p,s\rangle|
  &\leq
  |\widehat t-\langle p,s\rangle|
  +|\langle p-\widehat p,s\rangle| \\
  &\leq(1+\sqrt2)\eta.
\end{aligned}
\]
Set
\[
  r_e=(1+\sqrt2)\eta.
\]

\begin{lemma}[Complete directional jump assignment]
\label{lem:jump-assignment}
Suppose
\[
  \Delta_s(\widehat V)>2r_e.
\]
Then every extracted nonzero event in direction $s$ is assigned to a unique
reconstructed vertex by the radius-$r_e$ test.  Assigning jump value zero to
every reconstructed vertex receiving no event recovers the complete exact
jump vector
\[
  \bigl(J_s(p)\bigr)_{p\in V}.
\]
\end{lemma}

\begin{proof}
The preceding estimate assigns every extracted event to its generating
vertex.  The gap condition prevents one event from lying within radius $r_e$
of two reconstructed vertices.  Conversely, the complete event-extraction
theorem ensures that every exact nonzero jump produces an extracted event.
Therefore a vertex receiving no event has exact jump zero.
\end{proof}

The last step is where completeness of sampled event extraction is essential:
absence can be interpreted as a zero jump only because missing nonzero events
have already been excluded.

\subsection{Collective adjacency measurements}
\label{subsec:collective}
Fix an ordering $\widehat p_1,\ldots,\widehat p_n$ of the recovered
vertices, and index unknown edges by $\{i,j\}$, $i<j$.  For a generic
direction $s$ define the $n\times\binom n2$ zero-one matrix
\[
 (B_s)_{i,\{k,l\}}=
 \begin{cases}
 1,&i\in\{k,l\}\text{ and the other endpoint projects below }\widehat p_i,\\
 0,&\text{otherwise}.
 \end{cases}
\]
For a finite direction family $S$, let $B_S$ denote the vertical
concatenation of these matrices.  Put $x_{ij}=\mathbf1_{\{p_i,p_j\}\in E}$.

\begin{lemma}[Collective jump equations]
\label{lem:collective-jumps}
Suppose each $s\in S$ satisfies
$\Delta_s(\widehat V)>2(1+\sqrt2)\eta$ and the complete sampled-event
hypothesis \textup{(H1)} holds.  If $J_s(p_i)$ is the exactly assigned
jump (zero for a vertex with no extracted event), then
\[
 B_Sx=y_S,\qquad (y_S)_{s,i}=1-J_s(p_i).
\]
If $\operatorname{rank}_{\mathbb Q}B_S=\binom n2$, the edge vector is
uniquely determined by exact rational elimination.
\end{lemma}
\begin{proof}
The strict margin ensures both correct assignment of extracted events
and agreement of the true and reconstructed projection orders by the
existing event-assignment and order-transfer estimates.  Hypothesis
\textup{(H1)} excludes missing nonzero events.  The lower-star jump
identity is $J_s(p_i)=1-\sum_{j:\langle p_j,s\rangle<\langle p_i,s\rangle}x_{ij}$.
The coefficient of each $x_{ij}$ is precisely the indicated entry of
$B_s$.  Stacking gives the system; full column rank gives uniqueness.
\end{proof}

\subsection{Isolating direction pairs}
Let $\{\widehat p,\widehat q\}\subset\widehat V$ be an unordered target pair.
A pair of directions $(s_-,s_+)$ \emph{isolates}
$\{\widehat p,\widehat q\}$ if
\begin{enumerate}
  \item the order of $\widehat p$ and $\widehat q$ is reversed between
        $s_-$ and $s_+$; and
  \item the order of every other unordered pair of reconstructed vertices is
        unchanged.
\end{enumerate}
Fix once and for all an ordering of the reconstructed vertices and
index the coordinates of each projected pair-difference sign vector by
the unordered pairs $\{a,b\}$, using the same orientation $a-b$ in
every direction. For any direction $s$ with no projected ties, put
\[
 \sigma_s(\{a,b\})=\operatorname{sign}\langle a-b,s\rangle.
\]
Then the two order conditions above are equivalent to
$\sigma_{s_-}(\{p,q\})=-\sigma_{s_+}(\{p,q\})$ and
$\sigma_{s_-}(\{a,b\})=\sigma_{s_+}(\{a,b\})$ for every
other unordered pair. Indeed, for a nonzero projected difference,
its sign specifies exactly which of the two vertices precedes the
other, relative to the fixed orientation. Thus changing precisely
the target coordinate is necessary and sufficient for isolation.

Define its observable margin by
\[
  M_{pq}
  =\min\{\Delta_{s_-}(\widehat V),
          \Delta_{s_+}(\widehat V)\}.
\]

\begin{lemma}[Order-pattern transfer]
\label{lem:order-transfer}
If
\[
  M_{pq}>2\sqrt2\eta,
\]
then every pairwise order in each of $s_-$ and $s_+$ agrees for the exact and
reconstructed vertex sets.  Hence an isolating pair for
$\{\widehat p,\widehat q\}$ reverses exactly the corresponding exact pair
$\{p,q\}$.
\end{lemma}

\begin{proof}
For any two corresponding vertex pairs,
\[
  |\langle(a-b)-(\widehat a-\widehat b),s\rangle|
  \leq
  \|a-\widehat a\|_2+
  \|b-\widehat b\|_2
  \leq2\sqrt2\eta.
\]
A reconstructed projected difference whose absolute value exceeds this bound
therefore has the same sign as the exact projected difference.  Apply this in
both directions to every unordered pair.
\end{proof}

\subsection{The orientation-invariant edge identity}
For an isolating pair, define the observable orientation sign
\[
  \alpha_{pq}
  =\operatorname{sign}
    \langle\widehat q-
            \widehat p,s_-\rangle.
\]
By Lemma~\ref{lem:order-transfer}, this equals the corresponding exact order
sign.  If $\alpha_{pq}=1$, then $p$ is lower than $q$ in $s_-$ and becomes
higher in $s_+$.  The mutual edge, when present, is therefore added to the
lower degree of $p$ and removed from the lower degree of $q$.  The signs are
reversed when $\alpha_{pq}=-1$.

\begin{lemma}[Isolated order-reversal identity]
\label{lem:edge-identity}
Suppose $(s_-,s_+)$ reverses exactly the exact pair $\{p,q\}$.  Then
\[
  J_{s_+}(p)-J_{s_-}(p)
  =-\alpha_{pq}\mathbf 1_{\{p,q\}\in E},
\]
\[
  J_{s_+}(q)-J_{s_-}(q)
  =\alpha_{pq}\mathbf 1_{\{p,q\}\in E}.
\]
For every $r\notin\{p,q\}$,
\[
  J_{s_+}(r)-J_{s_-}(r)=0.
\]
\end{lemma}

\begin{proof}
Every relative order except that of $p$ and $q$ is unchanged.  Therefore the
lower-neighbor set of a vertex $r\notin\{p,q\}$ is unchanged.  At the two
target endpoints, the only possible change is the contribution of their
mutual adjacency.  Since $J_s=1-d_s^-$, the claimed signs follow from the
observable orientation convention.
\end{proof}

The absolute endpoint difference is consequently independent of how the
target pair was labeled.

\begin{theorem}[Orientation-invariant robust edge witness]
\label{thm:edge-witness}
Let $\{\widehat p,\widehat q\}$ be a reconstructed vertex pair and let
$(s_-,s_+)$ isolate it.  Suppose
\[
  M_{pq}>2(1+\sqrt2)\eta.
\]
Recover both complete jump vectors by the assignment rule of
Lemma~\ref{lem:jump-assignment}.  Then
\[
  \{p,q\}\in E
  \quad\Longleftrightarrow\quad
  |J_{s_+}(p)-J_{s_-}(p)|=1.
\]
Equivalently, for an edge the two endpoint differences are opposite integers
of absolute value one; for a nonedge, both are zero.  Every other vertex has
zero jump difference.
\end{theorem}

\begin{proof}
The margin satisfies
\[
  M_{pq}>2(1+\sqrt2)\eta=2r_e,
\]
so Lemma~\ref{lem:jump-assignment} recovers both complete jump vectors.  The
same condition is stronger than $M_{pq}>2\sqrt2\eta$, so
Lemma~\ref{lem:order-transfer} transfers the isolating order pattern to the
exact vertices.  Lemma~\ref{lem:edge-identity} then gives the stated
orientation-invariant criterion.
\end{proof}

\subsection{Searching for an isolating pair}
For the finite reconstructed set, pairwise orders can change only at the
finitely many projective directions orthogonal to reconstructed vertex
differences.  A target pair is testable by the preceding theorem whenever it
admits directions on opposite sides of its critical direction that reverse
only that pair and retain the strict margin required by
Theorem~\ref{thm:edge-witness}.

A dense rational enumeration of direction pairs is finite whenever such a
strictly successful pair exists: isolation and the strict margin persist on
an open subset of $S^1\times S^1$.  If several reconstructed pairs share the
same critical direction, crossing it reverses them together and the present
two-direction test may fail to isolate the target.  Failure to obtain a
certificate is not evidence that the target is a nonedge.

\begin{remark}[Finite geometric decision]
For rational finite-bit reconstructed vertices, the exact finite
critical-angle search of Theorem~\ref{thm:promised-polynomial} returns
a geometric YES/NO decision. A NO certificate is not evidence that the
target pair is a nonedge.
\end{remark}

\section{Global certified reconstruction}
\label{sec:main-theorem}

The preceding sections establish event extraction, antipodal cardinal
recovery, adaptive coordinate pairing, and two certified routes to
adjacency recovery.  We first state the pair-isolation theorem, then
its collective-identifiability strengthening.

Let
\[
  \eta=\omega+\frac{\Delta}{2}.
\]
Assume the cardinal directions are generic and write
\[
  \gamma_{\rm card}(G)
  =\min_{p\neq q}
    \min\{|\langle p-q,e_1\rangle|,
           |\langle p-q,e_2\rangle|\}.
\]
Let $\widehat\delta$ be the certified candidate-grid gap used by the pairing
stage.  For every unordered reconstructed vertex pair, let $M_{pq}$ be the
minimum reconstructed projected gap of its isolating direction pair.

\begin{theorem}[Certified reconstruction from sampled noisy concise curves]
\label{thm:main}
Let $G=(V,E)$ be a reduced straight-line plane graph with $n=|V|\geq2$.  Suppose:
\begin{enumerate}
  \item[\textup{(H1)}] the sampled observation model and the complete event-extraction
        hypotheses of Section~\ref{sec:setting} hold in every queried
        direction;
  \item[\textup{(H2)}] the cardinal directions are generic and
        \[
          4\eta<\gamma_{\rm card}(G);
        \]
  \item[\textup{(H3)}] the pairing search finds a direction with
        \[
          \widehat\delta>(4+2\sqrt2)\eta;
        \]
  \item[\textup{(H4)}] every unordered reconstructed vertex pair admits an isolating
        direction pair satisfying
        \[
          M_{pq}>2(1+\sqrt2)\eta.
        \]
\end{enumerate}
Then the adaptive reconstruction procedure terminates on this instance and
returns a straight-line graph
$\widehat G=(\widehat V,\widehat E)$ together with the unique correspondence
$\Phi:V\to\widehat V$ induced by the recovered cardinal-coordinate
matchings, such that
\[
  \max_{p\in V}\|\Phi(p)-p\|_2
  \leq\sqrt2\eta
\]
and
\[
  \{p,q\}\in E
  \quad\Longleftrightarrow\quad
  \{\Phi(p),\Phi(q)\}\in\widehat E.
\]
The procedure uses at most
\[
  n(n-1)+6
\]
directional concise Euler characteristic curves.  If each curve is sampled
at $N+1$ grid points, the number of scalar curve samples is at most
\[
  (N+1)\bigl(n(n-1)+6\bigr).
\]
\end{theorem}

\begin{proof}
Four cardinal queries recover the two coordinate sets by antipodal pooling
and $2\eta$-threshold clustering.  Hypothesis \textup{(H2)} separates all
clusters and gives coordinatewise error at most $\eta$.

Two additional antipodal queries in the certified pairing direction recover
the correct subset of the noisy Cartesian candidate grid.  Hypothesis
\textup{(H3)} simultaneously separates true event locations and makes the
candidate assignment unique.  Hence the recovered vertices satisfy the
stated Euclidean error bound.

For each of the $\binom n2$ unordered reconstructed vertex pairs, query its
two isolating directions.  Hypothesis \textup{(H4)} gives unique complete
jump-vector assignment and transfers the reconstructed order pattern to the
exact vertices.  The orientation-invariant endpoint jump-difference test then
recovers adjacency exactly.  The query count is
\[
  4+2+2\binom n2=n(n-1)+6.
\]
Strict success hypotheses ensure that the geometric certificates exist.
The displayed bound counts successful directional curves, not arithmetic
or observation-acquisition costs. A finite-bit complexity statement with
an explicit observation contract is given below.

\end{proof}

\begin{theorem}[Collective certified reconstruction]
\label{thm:collective-main}
Assume \textup{(H1)}--\textup{(H3)} of Theorem~\ref{thm:main}.
In place of \textup{(H4)}, assume the following condition:
\begin{enumerate}
\item[\textup{(H4-C)}] There exists a finite family $S$ of generic
directions with $\Delta_s(\widehat V)>2(1+\sqrt2)\eta$ for all $s\in S$
and $\operatorname{rank}_{\mathbb Q}B_S=\binom n2$.
\end{enumerate}
Then the reconstructed vertices have the error bound of
Theorem~\ref{thm:main}, and the exact adjacency vector is recoverable
from the sampled curves.  A family of at most $\binom n2$ admissible
directions suffices, so the total number of successful directional
queries is at most $6+\binom n2$.  This counts successful directional curves, not sampling ordinates or
failed acquisition attempts; the complete-observation contract
\textup{(H1)} is required for every selected direction.
\end{theorem}
\begin{proof}
The four cardinal and two pairing queries, using \textup{(H1)}--\textup{(H3)},
recover $\widehat V$ and its correspondence with $V$ as in the proof
of Theorem~\ref{thm:main}.  Lemma~\ref{lem:collective-jumps} gives
$B_Sx=y_S$, with exactly assigned jumps, and full column rank gives
the unique edge vector.  To reduce the family, begin with no rows and
retain a direction only if its block increases rank.  Each retention
increases rank by at least one, so at most $\binom n2$ blocks are needed.
\end{proof}

\begin{proposition}[Pair isolation is sufficient but not necessary]
\label{prop:collective-strict}
Condition \textup{(H4)} implies \textup{(H4-C)}.  The converse fails,
even for reduced straight-line plane graphs with distinct cardinal
coordinates and sufficiently small observation error.
\end{proposition}
\begin{proof}
For an isolating direction pair, subtract the two endpoint equations
for one endpoint of the target pair.  Every other pair has unchanged
relative order, hence cancels; the target edge variable has coefficient
$+1$ or $-1$.  Thus every coordinate row belongs to the row span of
the stacked measurement matrix, giving full rank.

For strictness, take $A=(0,0)$, $B=(2,1)$, $C=(1,3)$,
$D=(3,4)$, and edges $AB,AC,AD$.  This is a reduced plane star.
Since $B-A=D-C$, the pairs $AB$ and $CD$ reverse simultaneously,
so neither can be isolated.  Nevertheless the matrices for direction
vectors $(-8,-8),(-8,-3),(-8,3),(-8,7)$ have rank $6$ over
$\mathbb Q$ (with six columns).  All their projection gaps are positive;
for sufficiently small $\eta$ they meet the strict margin.  Fine
sampling satisfying \textup{(H1)} is assumed, not inferred from arbitrary
samples.
\end{proof}

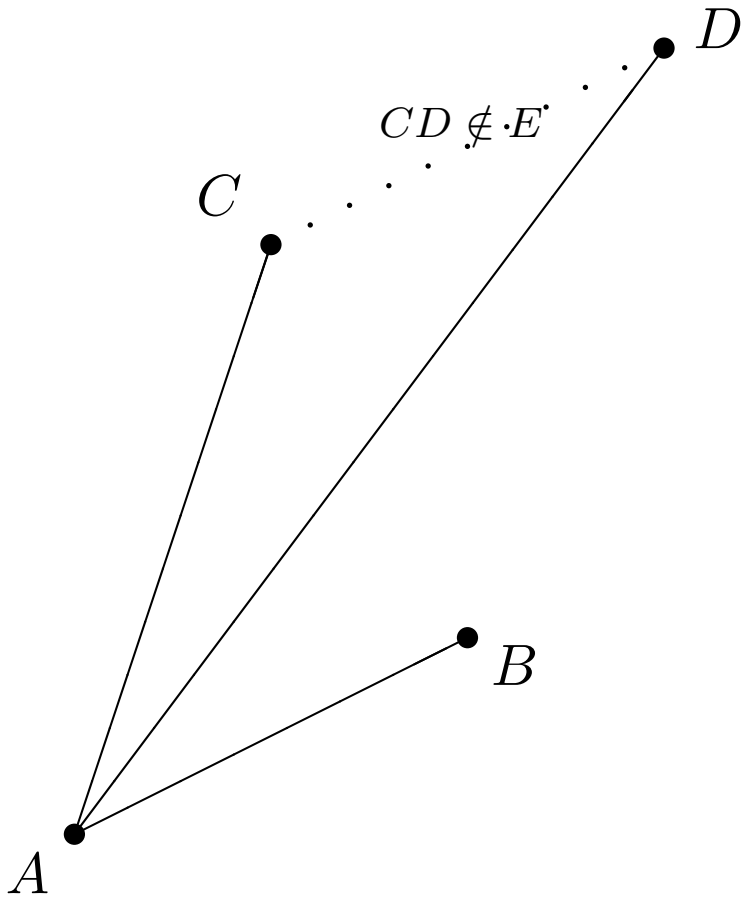
\begin{figure}[t]
\centering
\setlength{\unitlength}{1.3cm}
\begin{picture}(5.0,5.0)(-0.65,-0.45)
  \put(0,0){\line(2,1){2}}
  \put(0,0){\line(1,3){1}}
  \put(0,0){\line(3,4){3}}
  \put(0,0){\circle*{0.12}}
  \put(2,1){\circle*{0.12}}
  \put(1,3){\circle*{0.12}}
  \put(3,4){\circle*{0.12}}
  \put(-0.35,-0.3){$A$}
  \put(2.12,0.76){$B$}
  \put(0.62,3.15){$C$}
  \put(3.15,4.0){$D$}
  \multiput(1,3)(0.2,0.1){11}{\circle*{0.025}}
  \put(1.55,3.55){\scriptsize $CD\notin E$}
\end{picture}
\caption{The reduced plane star in Proposition~\ref{prop:collective-strict}.
The solid segments are its edges $AB,AC,AD$; dotted $CD$ is a
nonedge comparison segment.  Since $B-A=D-C=(2,1)$, the pairs $AB$
and $CD$ have the same critical directions and cannot be isolated
individually, although their collective jump measurements have full rank.}
\label{fig:collective-strict}
\end{figure}

Geometrically, the obstruction to pair isolation is a coincidence of
critical directions, not a loss of information in the full directional
jump system.  The parallel differences $B-A=D-C$ force two order
changes to occur together, whereas the remaining directions still
supply independent linear constraints.  Figure~\ref{fig:collective-strict}
illustrates why the full-rank criterion can certify reconstruction
beyond the pair-isolation regime.

\begin{lemma}[Finite-bit strict direction selection]
\label{lem:finite-bit-selection}
Let $P\subset\mathbb Q^2$ contain $m$ distinct points whose coordinate
encodings have at most $H$ bits, and let $T\geq0$ belong to the fixed
field $\mathbb Q(\sqrt2)$ with an $H$-bit coefficient encoding. There
is a deterministic algorithm polynomial in $m$ and $H$ that either
produces $t\in\mathbb Q\cup\{\infty\}$ satisfying
$|\langle p-q,u(t)\rangle|>T$ for every distinct $p,q\in P$,
or decides that no such direction exists. Moreover, it can enumerate
all sign vectors of projected pair differences realized by directions
satisfying the same strict all-pair margin, in polynomial bit
complexity, with rational witnesses of polynomial bit length.
For $m\leq1$, the conditions are vacuous and $t=0$ is a witness.
\end{lemma}

\begin{proof}
For $m\leq1$ there are no pair constraints, so return $t=0$
and the unique empty sign vector. Otherwise, for each unordered
pair form the degree-at-most-four boundary polynomial obtained
by substituting the stereographic formula into
$|\langle p-q,u(t)\rangle|=T$. Since $p\ne q$, this
polynomial is not identically zero: the absolute projection of a
nonzero vector cannot be constant over the circle. Its coefficients
lie in the fixed quadratic
field and have bit length $O(H)$ after a bounded number of arithmetic
operations. Square-free factorization retains each distinct root,
including a repeated root, without counting multiplicity. Root isolation
and comparison for bounded-degree polynomials over a fixed algebraic
number field have polynomial bit complexity
\cite{strzebonski-t:root-isolation:2019}: one may eliminate
$\sqrt2$ by taking the conjugate product, isolate the roots of the
resulting bounded-degree rational polynomial, and use exact signs in
$\mathbb Q(\sqrt2)$ to select the relevant roots. Standard
fixed-degree integer-polynomial root-separation bounds provide
polynomial-bit disjoint rational isolating intervals, also for roots from two different boundary polynomials, by
comparing their bounded-degree algebraic representations. Coincident
roots are merged exactly. In the conjugate-product approach, roots
of the conjugate factor that are not roots of the original polynomial
are discarded by exact evaluation over $\mathbb Q(\sqrt2)$.
For distinct roots of different boundary polynomials, exact algebraic
comparison (equivalently, a common-root test followed by isolating-interval
refinement) determines their order and detects equality. Since all degrees
are bounded and coefficient heights are polynomial in the input length,
fixed-degree root-separation bounds yield rational isolating endpoints
and rational points in each nonempty complementary interval with
polynomial binary length. Choose a rational witness between consecutive distinct
roots and test the strict inequalities and sign vector there; also
test $u(\infty)$. The number of boundary polynomials is $O(m^2)$,
and each has bounded degree. For each pair difference $d=(a,b)$, put
$F_d(t)=[a(1-t^2)+2bt]^2-T^2(1+t^2)^2$. Since $1+t^2>0$,
strict separation is equivalent to $F_d(t)>0$. Strict feasibility
is constant on each open cell. On a feasible cell every projected
pair difference has absolute value greater than $T\geq0$, hence is
nonzero and cannot change sign within the cell. Consequently one
sample per feasible cell determines its entire pair-order sign vector;
no additional zero-projection subdivision is needed. Boundary points
cannot satisfy the all-pair strict gap condition when they arise from
a pair in $P$, so no boundary witness is needed. The number of cells
and sign vectors examined is polynomial in $m$. Root isolation and
comparison have polynomial bit cost for these fixed-degree,
polynomial-height algebraic numbers; the root-separation bound
separately guarantees rational interior samples of polynomial bit
length. The resulting enumeration and all sign comparisons therefore
have polynomial bit complexity.
\end{proof}

\begin{lemma}[Finite-bit collective direction selection]
\label{lem:collective-finite-bit}
For rational reconstructed vertices and rational $\eta$, condition
\textup{(H4-C)} is decidable in polynomial bit complexity.  When it
holds, at most $\binom n2$ admissible rational-parameter directions
can be selected in polynomial bit complexity.
\end{lemma}
\begin{proof}
Use the rational circle parameterization $u(t)$ of
Lemma~\ref{lem:finite-bit-selection}.  For each pair difference
$d=(a,b)$ the strict gap condition is equivalent to positivity of
$[a(1-t^2)+2bt]^2-T^2(1+t^2)^2$, with
$T=2(1+\sqrt2)\eta$.  These are degree-at-most-four polynomials
over the fixed field $\mathbb Q(\sqrt2)$.  Their real roots partition
the parameter line into polynomially many cells; the missing circle
point $u(\infty)$ is checked separately.  On each open cell, both
admissibility and all pairwise order signs are constant.  After clearing rational denominators, the boundary polynomials have
fixed degree and coefficient bit length polynomial in the input
length.  Standard fixed-degree root-isolation and separation bounds
give polynomial-bit isolating intervals and rational interior
representatives: roots from distinct polynomials are compared exactly
(merging coincident roots), and conjugate-product roots are filtered
against the original polynomial. In particular, a nonempty cell
contains a rational witness of polynomial bit length, as in
Lemma~\ref{lem:finite-bit-selection}.  Form one block $B_s$
per feasible cell, and retain rank-increasing blocks.  If their
stack has rank less than $\binom n2$, no admissible full-rank family
exists; otherwise the retained blocks certify \textup{(H4-C)}.
\end{proof}

\subsection{A collective reconstruction procedure}
\label{subsec:collective-algorithm}

For clarity, the constructive content of Theorem~\ref{thm:collective-main}
is summarized as a single procedure.  Its success guarantee is
conditional on \textup{(H1)}--\textup{(H4-C)}; it is not an unconditional
method for detecting all events in arbitrary sampled curves.

\noindent\textbf{Collective reconstruction procedure.}
\begin{enumerate}
\item \textbf{Cardinal stage.} Query $\pm e_1,\pm e_2$, round the
  sampled values, extract the nonzero jumps and pool antipodal
  locations.  Cluster with threshold $2\eta$ to obtain
  $\widehat X,\widehat Y$.  The certified guarantee uses \textup{(H2)}.
\item \textbf{Pairing stage.} Form
  $\widehat C=\widehat X\times\widehat Y$.  Select a direction $u$
  with a certified candidate-grid gap
  $\widehat\delta>(4+2\sqrt2)\eta$, query $u,-u$, and assign
  their pooled event clusters to Cartesian candidates as in
  Theorem~\ref{thm:coordinate-pairing}.  This yields $\widehat V$.
\item \textbf{Collective direction stage.} Select admissible generic
  directions $s$ satisfying
  $\Delta_s(\widehat V)>2(1+\sqrt2)\eta$.
  Retain a direction only when its measurement block $B_s$
  increases the rank of the stacked matrix, until rank
  $\binom n2$ is attained.  Under rational finite-bit data,
  Lemma~\ref{lem:collective-finite-bit} provides a terminating
  geometric search; otherwise the existence assumption
  \textup{(H4-C)} supports finite-on-success enumeration.
\item \textbf{Jump and edge stage.} Query each retained direction,
  assign every extracted nonzero jump to its unique reconstructed
  vertex, and fill the remaining jump entries with zero under
  \textup{(H1)}.  Form $B_Sx=y_S$ and solve by exact elimination.
  Return the reconstructed graph with edge indicators $x_{ij}$.
\end{enumerate}

A finite geometric search can report that no admissible full-rank
family exists for the reconstructed rational candidate set; this is
\emph{not} a certificate that the hidden graph is nonreconstructible.
Malformed observations or failed stagewise certificates must not be
silently interpreted as valid jump data.  On a successful instance
satisfying the stated observation promises, at most
$6+\binom n2$ directional curves are used.  This is a successful-query
bound, not an unconditional bound on acquisition attempts or a new
end-to-end polynomial-time oracle theorem.  The latter distinction is
why Theorem~\ref{thm:promised-polynomial} below retains its separate
pair-isolation contract.

The following oracle theorem retains the pair-isolation search under
\textup{(H4)}.  The collective reconstruction theorem above is a
separate conditional route; its geometric direction-selection cost
does not by itself bound observation acquisition.

\begin{theorem}[Polynomial-time reconstruction with a promised observation oracle]
\label{thm:promised-polynomial}
Fix a reduced straight-line plane graph with $n\geq2$ vertices and a common
sampling grid of $N+1$ points. Assume the geometric and observation
hypotheses \textup{(H1)} and \textup{(H2)} of
Theorem~\ref{thm:main}. The grid endpoints, displacement and noise bounds,
and hence $\eta$, are rational with total encoding length at most $B$.
An observation oracle accepts every direction encoded by
$t\in\mathbb Q\cup\{\infty\}$, where $u(t)$ is given below and
$u(\infty)=(-1,0)$, and returns its $N+1$ rational samples,
each of encoding length at most $L$. Assume a uniform acquisition and
encoding cost at most $C_{\rm obs}(n,N,B,L)$ for every queried direction,
including adaptive directions of polynomial-bit rational parameter length.
This is an oracle promise, not a complexity conclusion about a physical
measurement device; it includes reading the direction encoding and producing
all $N+1$ encoded samples. All queries refer to the same graph and satisfy
\textup{(H1)}. The parameter $N$ is
charged in unary/output length rather than only through $\log N$.

On well-formed promised oracle responses, there is a terminating algorithm
that either returns \texttt{FAIL} or
reconstructs the vertices and adjacency as in Theorem~\ref{thm:main}.
The algorithm returns \texttt{FAIL} if a query response is not a list
of exactly $N+1$ rationals of the promised encoding length, if cardinal
clustering fails to produce exactly $n$ distinct representatives on either
axis, if the strict candidate-grid pairing certificate is absent, or if
any required strict edge-isolation certificate is absent. After pairing,
it also returns \texttt{FAIL} if clustering the pooled events fails to yield exactly $n$
representatives, or if those representatives cannot be assigned
injectively to $n$ distinct Cartesian candidates within the
stated matching radius. These are finite, exact, polynomial-bit checks;
no test purports to certify the hidden observation promises. If the
stagewise strict conditions \textup{(H3)} and \textup{(H4)} hold for the
candidate sets produced during execution, it returns the certified graph.
In every case it makes at most $Q=n(n-1)+6$ directional queries and has
bit complexity
\[
  Q\,C_{\rm obs}(n,N,B,L)+\operatorname{poly}(n,N,B,L).
\]
The correctness guarantee is conditional on the common hidden graph and
complete observation promises, which cannot be checked from the samples
alone. Outside these promises no reconstruction guarantee is asserted.
The algorithm's failure does not imply nonidentifiability or
nonreconstructibility of the hidden graph.
\end{theorem}

\begin{proof}
Round the rational samples to integers using the strict error bound
$\epsilon<1/2$ and difference consecutive rounded values. The complete
event-extraction promise identifies all nonzero jumps and locates them
within $\eta$ of their true heights. There are at most $N$ detected
events per direction; sorting, antipodal pooling and threshold clustering
use polynomially many comparisons of rational numbers of polynomial bit
length. Four cardinal queries recover the two coordinate lists, each of
size $n$, and hence a rational Cartesian candidate set of size at most
$n^2$.

For a finite rational candidate set $P$ and threshold $T$ in the fixed
quadratic field $\mathbb Q(\sqrt2)$, parameterize directions by
\[
 u(t)=\frac{(1-t^2,2t)}{1+t^2},\qquad t\in\mathbb R,
\]
with $u(\infty)=(-1,0)$ tested separately. The antipodal map is
$t\mapsto-1/t$ for nonzero finite $t$, exchanging $0$ and $\infty$. For every difference $d=(a,b)$,
the boundary $|\langle d,u(t)\rangle|=T$ is determined by
\[
 [a(1-t^2)+2bt]^2-T^2(1+t^2)^2=0.
\]
These polynomials have degree at most four and coefficients in the
fixed field $\mathbb Q(\sqrt2)$. Retain all distinct real root locations,
including those of repeated roots when $T=0$. Every boundary root is
infeasible for the strict predicate associated with its defining pair.
Exact root isolation and sorting partition the real parameter line into polynomially many open
cells. On each cell all strict separation signs are constant; test $F_d(t)>0$
for every pair difference $d$; rational
sample parameters of polynomial encoding length can be chosen by
fixed-degree root-separation bounds (Lemma~\ref{lem:finite-bit-selection}):
after clearing denominators,
coefficient heights are polynomially bounded in the input lengths;
constant-degree algebraic root separation yields polynomial-bit isolating
intervals and rational interior samples. Testing all cells and the omitted
direction therefore decides the strict all-pair separation predicate
in polynomial bit complexity.

Apply this decision procedure to the Cartesian candidate grid with
$T=(4+2\sqrt2)\eta$. A positive certificate gives precisely the
candidate-grid gap in \textup{(H3)}. Two antipodal observations in the
selected direction then recover the unique candidate subset by clustering
the pooled events into $n$ representatives and assigning each representative
to its unique candidate within radius $(1+\sqrt2)\eta$, as in
Theorem~\ref{thm:coordinate-pairing}. No exhaustive enumeration of
candidate subsets is required. Explicitly, construct the bipartite
incidence relation between the $n$ pooled event representatives and
the at most $n^2$ Cartesian candidates by exact comparison with the
stated radius. Under the strict grid-gap certificate, each representative
has at most one incident candidate: two candidates in the same radius
ball would be separated by at most twice that radius, contrary to the
certified gap. Reject if any representative has no incident candidate
or if two representatives select the same candidate. Otherwise these
unique selections form the required injection. Constructing and
checking this relation takes at most $O(n^3)$ rational distance
comparisons and does not invoke a general exponential matching search.

For each reconstructed vertex pair, apply the same finite cell
decomposition with $T=2(1+\sqrt2)\eta$. Record the full sign vector
of projected pair differences on each feasible cell. By the fixed pair-coordinate convention in
Section~\ref{sec:edges}, two feasible cells give an
isolating direction pair if and only if their sign vectors differ
exactly in the target coordinate. Necessity and sufficiency follow
because every feasible projected pair difference is nonzero, and its
sign records its pairwise order. Feasibility in both cells gives
$M_{pq}>T=2(1+\sqrt2)\eta$, exactly the strict margin in
\textup{(H4)}. Conversely, any isolating pair satisfying that
margin belongs to feasible cells (or the separately tested
$t=\infty$ direction), whose sign vectors differ exactly at the
target pair. Thus the finite search is complete in both directions.
This comparison uses polynomially many exact sign operations. The two selected observations are processed
by sorting extracted events and reconstructed heights; assign each
nonzero jump to its unique vertex within radius $(1+\sqrt2)\eta$ and
fill unmatched vertices with zero. Completeness in \textup{(H1)}
justifies the latter step. The endpoint jump-difference identity then
recovers adjacency.

For completeness, we give a stagewise bit-height ledger. Write
$h(r)$ for the maximum binary length of the reduced numerator and
positive denominator of a rational $r$. A sum or product of two
rationals of heights at most $h_1,h_2$ has height at most
$h_1+h_2+O(1)$; division has the same bound when defined. In
particular, a bounded number of arithmetic operations on a bounded
number of rational inputs of height at most $h$ produces height
$O(h+1)$. We use reduced rational representations after every
operation, rather than expanding nested symbolic expressions.

The input grid endpoints and error parameters have height $O(B)$.
The $N+1$ oracle values in each direction have height at most $L$.
Grid midpoints and rounded event locations have height
$O(B+\log(N+1))$; finite differences of adjacent samples have
height $O(L)$, since each uses a fixed number of additions and
subtractions. Threshold comparisons use only these values and the
rational error parameters. Each cardinal coordinate representative
is an arithmetic mean of at most $2N$ pooled locations (from the two
antipodal directions), so its
height is $O((N+1)(B+\log(N+1))+\log(N+1))$. This deliberately
coarse bound is polynomial because $N$ is charged in unary.
Consequently the at most $n^2$ Cartesian candidate points have
coordinate height bounded by a polynomial $H_0(n,N,B,L)$.

For a direction search on $m$ points of height at most $H$, the
pairwise differences and the threshold $T\in\mathbb Q(\sqrt2)$
have coefficient height $O(H+B+1)$. The boundary polynomials
have degree at most four, with coefficient height
$O(H+B+1)$ in the fixed quadratic field. Lemma~\ref{lem:finite-bit-selection}
therefore produces rational cell witnesses of height at most a
fixed polynomial $R(m,H+B+1)$ and performs polynomially many
bit operations. The antipodal rational parameter has comparable
height, since it is $-1/t$ (with $0$ and $\infty$ exchanged).
The components of $u(t)$ are quotients of degree-two rational
polynomials, so their heights are $O(R(m,H+B+1)+1)$.
Each projected coordinate and pair difference uses a bounded
number of rational operations and hence has height
$O(H+R(m,H+B+1)+1)$.

Apply this first with $m\leq n^2$ and $H=H_0$. The resulting
pairing-direction projections, event-to-candidate comparisons,
and the selected subset of at most $n$ reconstructed vertices
therefore have height bounded by a polynomial $H_1(n,N,B,L)$.
No arithmetic averaging of selected candidate coordinates is
needed. Next apply the same root-isolation and witness bounds
separately to each of the $\binom n2$ edge searches, now with
$m\leq n$ and $H=H_1$. These searches do not feed their selected
directions back into the reconstructed vertex coordinates, so
there is no iterated growth of the height bound across edge tests.
The jump-vector assignments and endpoint differences use
$O(1)$ rational operations per entry on $L$-bit samples, and
therefore also have polynomial height. Sorting, clustering,
matching, and sign comparisons operate on polynomially many
rational quantities of these polynomial heights. This proves a
polynomial bound for every intermediate rational encoding, and
hence for the non-oracle bit cost in $n,N,B,L$.

The geometric searches require no trial observations. Four cardinal,
two pairing, and two observations per vertex pair give $Q$ calls,
which yields the asserted bound after charging the oracle cost.
\end{proof}

\begin{remark}[Computational and logical scope]
The theorem is a promised-input result. It neither verifies that
arbitrary observed data arise from a single hidden graph nor certifies
the horizontal deformation or completeness assumptions from finitely
many samples. Its polynomial dependence is on $N$, not on $\log N$;
reading $N+1$ samples already takes linear time in $N$. The original
geometric error and adjacency conclusions are unchanged.
\end{remark}

Let $\mathcal S(G)$ denote the geometric vertex and edge simplices and define
\[
  \kappa(G)=
  \min\{\operatorname{dist}(\sigma,\tau):
  \sigma,\tau\in\mathcal S(G),\
  \operatorname{vert}(\sigma)\cap
  \operatorname{vert}(\tau)=\varnothing\},
\]
with $\kappa(G)=+\infty$ when the indexing set is empty.

\begin{corollary}[Planar output]
\label{cor:planarity}
Under the hypotheses of Theorem~\ref{thm:main}, if
\[
  \sqrt2\eta<\frac{\kappa(G)}2,
\]
then the returned straight-line realization $\widehat G$ is plane.
\end{corollary}

\begin{proof}
Moving every vertex by at most $\sqrt2\eta$ moves every vertex or edge simplex
by at most the same Hausdorff distance.  Geometric simplices with disjoint
vertex sets therefore remain disjoint.  Incident reconstructed edges cannot
overlap beyond their common endpoint, because that would place one
noncommon endpoint on a nonincident edge.  Thus all simplicial intersection
conditions are preserved.
\end{proof}

\begin{remark}[Algorithmic scope]
Theorem~\ref{thm:promised-polynomial} supplies a total finite geometric
YES/NO search under rational finite-bit candidate data. Its negative
outcome does not certify nonreconstructibility, and its running-time
conclusion is conditional on the promised observation oracle.
\end{remark}

\section{Obstructions and sharp boundaries}
\label{sec:obstructions}

The hypotheses of Theorem~\ref{thm:main} separate identifiable, certified
instances from genuine failure mechanisms.  This section records those
mechanisms and clarifies what a failed certificate does and does not imply.

\subsection{Concise cancellation and degree-two vertices}
If a degree-two vertex $p$ has one neighbor below and one above in direction
$s$, then $d_s^-(p)=d_{-s}^-(p)=1$ and
\[
  J_s(p)=J_{-s}(p)=0.
\]
Thus neither member of the antipodal pair reveals the vertex.  As the two
incident edges approach collinearity, the set of directions from which a
noncollinear degree-two vertex is visible may become arbitrarily small.  No
uniform antipodal theorem of the present form can include all such vertices.

Inserting a collinear degree-two vertex into an edge changes the combinatorial
subdivision without changing the geometric realization.  Recovering that
subdivision calls for a richer, cell-sensitive observation model and is not
part of the concise geometric inverse problem considered here.

\subsection{Cardinal clustering}
Same-vertex antipodal observations may be $2\eta$ apart.  If two exact
cardinal coordinates are separated by $\gamma$, observations from the two
vertices may be as close as $\gamma-2\eta$.  Hence the threshold rule cannot
universally distinguish the cases when
\[
  \gamma\leq4\eta.
\]
Failure of this inequality does not prove universal nonrecoverability; it
means that the present deterministic certificate no longer separates the
admissible error intervals.

\subsection{Sampling resolution and value noise}
The strict bound $\varepsilon<1/2$ is sharp for nearest-integer rounding.  At
error $1/2$, an observation can lie midway between consecutive integer Euler
values.  If several nonzero events occur in one cell, endpoint samples reveal
only their sum; opposite jumps may cancel and produce no detected event.
Therefore event spacing, adaptive refinement, or richer local observations
are indispensable for complete extraction.

The location error $\eta=\omega+\Delta/2$ has two distinct sources:
horizontal deformation and midpoint localization.

\subsection{Pairing-certificate failure}
If the maximal projected gap of the noisy Cartesian grid does not exceed
$(4+2\sqrt2)\eta$, the one-direction pairing certificate fails.  This does
not imply that the pairing is nonunique under the full data, nor does it
exclude recovery from several additional directions.

\subsection{Parallel critical directions}
If several reconstructed pairs share one critical projective direction,
crossing it reverses them simultaneously.  The two-direction test of
Theorem~\ref{thm:edge-witness} may then fail to isolate one target pair.
Failure to find an isolating pair is a failure of certification, not evidence
that the target is a nonedge.

\subsection{Orientation}
For a fixed endpoint labeling, an edge may produce jump difference $1$ or
$-1$, depending on which endpoint is lower in $s_-$.  Thus the invariant
criterion is
\[
  |J_{s_+}(p)-J_{s_-}(p)|=1,
\]
unless the orientation sign is explicitly included.

\subsection{Finite-on-success search}
The successful sets for pairing and isolation are open, so dense rational
enumeration reaches them in finite time whenever the strict certificates
exist.  If no certificate exists, enumeration may continue indefinitely.  For rational finite-bit candidate data, the exact critical-angle
optimization of Theorem~\ref{thm:promised-polynomial} does give a terminating
geometric YES/NO decision. The promised observation contract remains
necessary for the reconstruction guarantee; a geometric NO is not a
nonreconstructibility certificate.

\subsection{Planarity clearance}
If every vertex moves by at most $\rho$, two disjoint simplices can
lose as much as $2\rho$ of separation.  The strict condition
\[
  \rho<\frac{\kappa(G)}2
\]
is therefore the natural clearance condition in the Hausdorff argument.

\subsection{Meaning of certificate failure}
A stage may pass its certificate, may be proved unable to pass by a finite
global optimization, or may simply not yet have been certified by the
finite-on-success search.  Only the first outcome is used by
Theorem~\ref{thm:main}; the third must not be converted into a negative
structural conclusion.

\section*{Statements and Declarations}
\noindent\textbf{Competing Interests.}
The authors declare that they have no competing interests.

\section*{AI methodology}
Microsoft Copilot was used to assist with literature review,
language and presentation,
and Python code for computational verification of the algorithm.
The mathematical arguments, results, and conclusions are those of the authors.
The authors independently reviewed and verified all AI-assisted output
and retain full responsibility for the content of the manuscript.

\bibliographystyle{plainnat}
\bibliography{references}
\end{document}